\documentclass[11pt]{article}

\usepackage[margin=1in]{geometry}
\usepackage{amsmath,amssymb,amsthm}
\usepackage{mathtools}
\usepackage{booktabs}
\usepackage{graphicx}
\usepackage{enumitem}
\usepackage[hidelinks]{hyperref}
\usepackage{float}
\usepackage[section]{placeins}

\newtheorem{theorem}{Theorem}[section]
\newtheorem{lemma}[theorem]{Lemma}
\newtheorem{proposition}[theorem]{Proposition}

\theoremstyle{definition}

\newtheorem{algorithm}[theorem]{Algorithm}
\theoremstyle{remark}
\newtheorem{remark}[theorem]{Remark}

\newcommand{\R}{\mathbb{R}}
\newcommand{\tr}{\operatorname{tr}}
\newcommand{\Sint}{S^{\circ}}
\newcommand{\norm}[1]{\lVert #1 \rVert}
\newcommand{\op}{\mathrm{op}}
\newcommand{\SDPG}{SDP-G}
\newcommand{\SDPR}{SDP-R}

\title{Interior Point Methods for Local Cubic Minimization}
\author{Jeffrey Zhang\thanks{UC Riverside, Department of Statistics. \texttt{jeffrey.zhang1@ucr.edu}}}
\date{}

\begin{document}
\maketitle

\begin{abstract}
We show that a cubic polynomial $p$ can be minimized over its convexity region
$S = \{x : \nabla^2 p(x) \succeq 0\}$ by a standard path-following interior point method. This is because a cubic polynomial is compatible, in the sense of Nesterov and Nemirovskii, with the log-determinant barrier of its Hessian, so the usual analysis applies and the method needs $O(\sqrt{n}\log(n/\varepsilon))$ Newton steps from a point near the
central path. Each step works directly in the original variables, avoiding the semidefinite
programs previously used for this problem. The motivating application is third-order Newton
methods, where each iteration minimizes a cubic Taylor model. In experiments, the method returns
the same solutions as the semidefinite programming approach and is up to $38$ times faster.
\end{abstract}



\section{Introduction}

Ahmadi and Zhang \cite{ahmadi2022complexity} showed that, in contrast to quartic and higher-degree
polynomials, local minima of a cubic polynomial $p$ can be found by semidefinite programming.
The central object is the \emph{convexity region}
\[
S = \{x \in \R^n : \nabla^2 p(x) \succeq 0\},
\]
a spectrahedron on which $p$ is convex, and the problem
\begin{equation}\label{eq:P}
p^* = \inf_{x \in \R^n} \; p(x) \quad \text{subject to} \quad \nabla^2 p(x) \succeq 0.
\end{equation}
When $p$ has a second-order point, the minimizers of~\eqref{eq:P} are exactly its second-order
points, and the closure of the set of local minima when one exists \cite[Thm.~4.7]{ahmadi2022complexity}.
These points are the feasible set of an SDP in $O(n^2)$ variables built from the coefficients of
$p$ \cite[Cor.~6.5]{ahmadi2022complexity}. Since the paper also gives a reduction in the opposite
direction \cite[Thms.~5.3 and 5.4]{ahmadi2022complexity}, local minimization of cubics and semidefinite
programming are equivalent in complexity.

That cubic minimization is at least as hard as semidefinite programming is perhaps to be
expected. Any method that solves~\eqref{eq:P}, or finds a
second-order point or local minimum of $p$, in particular produces a point of the convexity
region, and since convexity regions of cubics are as general as spectrahedra
\cite[Thm.~4.12]{ahmadi2022complexity}, producing such a point is a semidefinite feasibility problem. This raises a natural question:
\begin{quote}
\emph{Does the semidefinite programming lower bound come only from locating the convexity region?
Or, once a point in the interior of the convexity region is known, is semidefinite programming
still needed to minimize a cubic?}
\end{quote}

Beyond its theoretical interest, the question matters for third-order Newton methods
\cite{zhang2022third,cai2026globally}, which replace the quadratic model of Newton's method with a cubic Taylor
model and move to a local minimum of that model, computed by an SDP. In this setting a point in
the interior of the convexity region is available for free. At an iterate $x^k$ where the
Hessian of $f$ is positive definite, the model's quadratic part is $Q = \nabla^2 f(x^k) \succ 0$, so
the expansion point itself is interior to the model's convexity region. Where it is not, the same
holds after the Levenberg--Marquardt-type regularization $\nabla^2 f(x^k) + \alpha I$ recommended
in \cite[Sec.~4.2]{zhang2022third} and explored more deeply in \cite{cai2026globally}. Throughout this paper we therefore assume that $Q \succ 0$, which after a
translation is the same as being given an interior point.

In this application the SDP is also the main practical obstacle. The lifted formulations have
about $n^2/2$ variables, so a generic interior point SDP solver forms and factors a dense Schur
complement of that size, spending $O(n^6)$ operations per iteration and requiring $O(n^4)$
memory. Making third-order Newton methods practical therefore requires a way to compute their
steps without solving an SDP. The SDP also ties each outer iteration to a general-purpose solver, is
difficult to warm-start across iterations, offers no natural way to exploit structure in the
third-derivative tensor, and, when the model has no local minimum, relies on lifted formulations
whose behavior is not well understood: in our experiments, the gradient-constrained
SDP~\eqref{eq:sdpg} never returned a stationary point on such instances, so the SDP approach
needed a second, relaxed SDP on every one of them (Section~\ref{sec:exp}).

We show that, given an interior point, the SDP is not needed. That an interior point method
should be the tool is perhaps natural: semidefinite programs are themselves predominantly solved by
interior point methods built on the log-determinant barrier
\cite{nesterov1994interior,alizadeh1995interior,helmberg1996interior,vandenberghe1996semidefinite,todd2001semidefinite}, and the constraint
$\nabla^2 p(x) \succeq 0$ is a linear matrix inequality in $x$. What is not automatic is that this
barrier cooperates with the nonlinear objective $p$, which an SDP solver avoids by lifting. When
$Q \succ 0$, the cubic is
\emph{compatible} with the barrier $F(x) = -\log\det\nabla^2 p(x)$ in the sense of Nesterov and
Nemirovskii \cite{nesterov1994interior}:
\[
\big|D^3p(x)[v,v,v]\big| \le D^2p(x)[v,v]\,\sqrt{D^2F(x)[v,v]}.
\]
Consequently $tp + F$ is self-concordant for every $t \ge 0$, and \eqref{eq:P} can be solved by a
standard path-following method in $O(\sqrt{n}\log(n/\varepsilon))$ Newton steps in the original
$n$ variables from a point near the central path. The semidefinite constraint does not disappear, but it enters only through the
barrier, so each step is dense linear algebra on $n\times n$ matrices at $O(n^4)$ cost. No lifting,
relaxation or SDP solver is involved, and the method returns a certificate $p(x) - p^* \le n/t$
in the original variables whether or not $p$ has a local minimum. The method computes approximate
solutions; it does not resolve the exact-arithmetic questions raised in \cite[Sec.~5]{ahmadi2022complexity},
where cubics with irrational or exponentially large minimizers are exhibited.

\paragraph{Contributions.} Our contribution is the theoretical analysis and development of
interior point methods for cubic minimization. Two ingredients are needed. The first is
self-concordance. We show that a cubic is compatible with the log-determinant barrier of its
Hessian (Lemma~\ref{lem:compat}), so that $tp + F$ is self-concordant for every $t \ge 0$
(Theorem~\ref{thm:sc}). Compatibility is an instance of the general notion of Nesterov and
Nemirovskii \cite[Ch.~3 and 5]{nesterov1994interior}, and related conditions linking a nonlinear
convex objective to a barrier appear in \cite{jarre1992interior,den1992classical}; what is new is
that it holds for cubics. The second
ingredient is the central path, which needs its own analysis because the objective is nonlinear
and the convexity region is in general unbounded. We show that the path exists and is unique for
every $t > 0$, that it satisfies $p(x_t) - p^* \le n/t$, and that it converges to the local
minimum of $p$ when it exists (Section~\ref{sec:path}).

Once these are in place, the standard short-step path-following method applies, with the nonlinear objective entering through Theorem~\ref{thm:sc}, one lemma and the gap bound. From a point near the
central path it needs $O(\sqrt{n}\log(n/(t_0\varepsilon)))$ Newton steps, each costing $O(n^4)$
operations (Section~\ref{sec:impl}). Finally, we benchmark the method against the SDP
formulations (Section~\ref{sec:exp}). It agrees with them to within solver tolerance, is $27$ to
$38$ times faster in median time at $n = 50$, and yields the same third-order Newton steps even when
the cubic model has no local minimum.

\section{Preliminaries}\label{sec:prelim}

\paragraph{Cubic polynomials.} We write
\[
p(x) = \tfrac{1}{6} H[x,x,x] + \tfrac{1}{2} x^\top Q x + b^\top x + c,
\]
where $H$ is a fully symmetric third-order tensor and $Q$ is symmetric. Throughout, $Q$ is assumed to be positive definite. For $u \in \R^n$, $H[u]$
denotes the symmetric matrix with entries
\[
H[u]_{ij} = \sum_{k=1}^n H_{ijk}\, u_k,
\]
and we write $H_i = H[e_i]$ for the slices of $H$, so that $H[x] = \sum_i x_i H_i$. The gradient
of $p$ and its entries are
\[
\nabla p(x) = \tfrac12 H[x]x + Qx + b, \qquad
\big(\nabla p(x)\big)_i = \tfrac12 x^\top H_i x + e_i^\top Q x + b_i,
\]
and the Hessian is the affine matrix function
\[
A(x) \coloneqq \nabla^2 p(x) = Q + H[x].
\]
The convexity region of $p$ and its interior are
\[
S = \{x : A(x) \succeq 0\}, \qquad \Sint = \{x : A(x) \succ 0\},
\]
and $0 \in \Sint$ because $A(0) = Q \succ 0$.
Because $A$ is affine, $S$ is closed and convex, and $p$ is convex on $S$ because its Hessian is
positive semidefinite there.

For $x \in \Sint$ and $v \in \R^n$, define the normalized direction matrix
\[
R(x,v) \coloneqq A(x)^{-1/2}\, H[v]\, A(x)^{-1/2}.
\]

\paragraph{Semidefinite formulations.} The SDP approach of \cite{ahmadi2022complexity,zhang2022third} introduces a
matrix variable $Y \in \mathbb{S}^n$ for the product $xx^\top$ and a scalar variable $z$ for
$x^\top\nabla^2 p(x)\,x$, and writes $y$ in place of $x$. Define
\[
g(Y,y) = \sum_{i=1}^n \tr(H_i Y)\, e_i + Qy, \qquad
T(Y,y,z) = \begin{bmatrix} \sum_i y_i H_i + Q & g(Y,y) \\ g(Y,y)^\top & z \end{bmatrix}, \qquad
M(Y,y) = \begin{bmatrix} Y & y \\ y^\top & 1 \end{bmatrix}.
\]
The main formulation is the \emph{gradient-constrained SDP}
\begin{equation}\label{eq:sdpg}
\tag{\SDPG}
\min_{Y,\,y,\,z} \; \tfrac13 \tr(QY) + b^\top y + \tfrac16 z
\quad \text{subject to} \quad
\begin{aligned}[t]
& \tfrac12 \tr(H_i Y) + e_i^\top Q y + b_i = 0, \quad i = 1,\dots,n,\\
& T(Y,y,z) \succeq 0, \quad M(Y,y) \succeq 0,
\end{aligned}
\end{equation}
whose equality constraints are lifted stationarity conditions. Since it targets second-order
points, it can fail when the cubic has none; the \emph{relaxed SDP} drops these constraints:
\begin{equation}\label{eq:sdpr}
\tag{\SDPR}
\min_{Y,\,y,\,z} \; \tfrac13 \tr(QY) + b^\top y + \tfrac16 z
\quad \text{subject to} \quad T(Y,y,z) \succeq 0, \quad M(Y,y) \succeq 0.
\end{equation}
Each has about $n^2/2$ scalar variables and two semidefinite constraints of size
$(n+1)\times(n+1)$. We use the fallback scheme of the implementation of \cite{zhang2022third}. It first solves
\eqref{eq:sdpg} and accepts its solution $y$ if $y$ is
stationary up to a specified precision. Otherwise it solves~\eqref{eq:sdpr}, which is feasible whenever $Q \succ 0$~\cite{zhang2022third},
and returns whichever of the feasible candidates has the lower value of $p$; if neither is feasible, it
returns the Newton step $-Q^{-1}b$. A candidate $y$ counts as feasible if $\lambda_{\min}(\nabla^2 p(y)) \ge -10^{-8}\max(1,\norm{\nabla^2 p(y)})$. In particular, when the minimizer of~\eqref{eq:P} lies on
$\partial S$, so that $p$ has no stationary point in $S$, a feasible solution of~\eqref{eq:sdpg} is
never accepted directly, and empirically the \SDPR{} solution is chosen in most instances.

To see what these problems relax, take any $y \in \R^n$ and substitute
\[
Y = yy^\top, \qquad z = y^\top\nabla^2 p(y)\,y.
\]
Then
\[
g(yy^\top, y) = H[y]y + Qy = \nabla^2 p(y)\,y,
\]
so
\[
T(yy^\top, y, z) = \begin{bmatrix} I \\ y^\top \end{bmatrix} \nabla^2 p(y)
\begin{bmatrix} I & y \end{bmatrix},
\]
which is positive semidefinite exactly when $\nabla^2 p(y) \succeq 0$. The objective becomes
\[
\tfrac13 y^\top Q y + b^\top y + \tfrac16\big(H[y,y,y] + y^\top Q y\big) = p(y),
\]
and the equality constraints of~\eqref{eq:sdpg} become $\nabla p(y) = 0$. Hence~\eqref{eq:sdpg} is
a relaxation of minimizing $p$ over its second-order points, and~\eqref{eq:sdpr} is a relaxation
of~\eqref{eq:P}. When $p$ has a second-order point, the constraints of~\eqref{eq:sdpg} together with
a zero duality-gap condition describe exactly the set of second-order points
\cite[Cor.~6.5]{ahmadi2022complexity}, and~\eqref{eq:sdpg} then recovers a second-order point \cite{zhang2022third}.
Whether~\eqref{eq:sdpr} is exact for~\eqref{eq:P} in general is not known (Section~\ref{sec:conc}).

\paragraph{The barrier.} Let $F(x) = -\log\det A(x)$ on $\Sint$. Because $A$ is affine, its
directional derivatives are
\[
D^2F(x)[v,v] = \tr R(x,v)^2, \qquad D^3F(x)[v,v,v] = -2\tr R(x,v)^3.
\]

\paragraph{Self-concordance.} A closed convex $C^3$ function $f$ on an open convex set is
\emph{self-concordant} if
\[
\big|D^3f(x)[v,v,v]\big| \le 2\big(D^2f(x)[v,v]\big)^{3/2} \qquad \text{for all } x, v,
\]
and a \emph{$\nu$-self-concordant barrier} if, in addition,
\[
\big|Df(x)[v]\big| \le \big(\nu\, D^2f(x)[v,v]\big)^{1/2} \qquad \text{for all } x, v.
\]
The Newton decrement of $f$ at $x$ is
\[
\lambda_f(x) = \big(\nabla f(x)^\top \nabla^2 f(x)^{-1} \nabla f(x)\big)^{1/2}.
\]
We use four standard facts \cite{nesterov1994interior}, \cite[Ch.~4]{nesterov2013introductory},
\cite{renegar2001mathematical,vandenberghe2004convex}:
\begin{enumerate}[label=(F\arabic*)]
  \item\label{fact:barrier} $F$ is an $n$-self-concordant barrier for $S$. This holds because
        $-\log\det$ is an $n$-self-concordant barrier for the $n\times n$ positive semidefinite
        cone, and the property is preserved under affine maps.
  \item\label{fact:nu} If $F$ is a $\nu$-self-concordant barrier, then for all $x$ in the interior
        and $y$ in the closure of its domain,
        \[
        \nabla F(x)^\top(y - x) \le \nu.
        \]
  \item\label{fact:newton} If $f$ is self-concordant and $\lambda_f(x) < 1$, then the Newton step
        $x^+ = x - \nabla^2 f(x)^{-1}\nabla f(x)$ stays in the domain and satisfies
        \[
        \lambda_f(x^+) \le \left(\frac{\lambda_f(x)}{1-\lambda_f(x)}\right)^2.
        \]
 \item\label{fact:dist} If $f$ is self-concordant with minimizer $x_f$ and $\lambda_f(x) < 1$, then
    \[
    \big((x - x_f)^\top \nabla^2 f(x)\,(x - x_f)\big)^{1/2} \le \frac{\lambda_f(x)}{1 - \lambda_f(x)}.
    \]
\end{enumerate}
We write $\norm{\cdot}_F$ for the Frobenius norm and $\norm{\cdot}_\op$ for the spectral norm.

\section{Compatibility and self-concordance}\label{sec:sc}

For $t \ge 0$ define the penalized function on $\Sint$:
\[
\Phi_t(x) = t\, p(x) - \log\det\big(Q + H[x]\big).
\]

\begin{lemma}[Compatibility]\label{lem:compat}
For all $x \in \Sint$ and $v \in \R^n$,
\[
\big|D^3p(x)[v,v,v]\big| \;\le\; D^2p(x)[v,v]\,\sqrt{D^2F(x)[v,v]}.
\]
\end{lemma}

\begin{proof}
The third and second directional derivatives of $p$ are
\[
D^3p(x)[v,v,v] = H[v,v,v] = v^\top H[v]\,v, \qquad D^2p(x)[v,v] = v^\top A(x)\,v.
\]
With $z = A(x)^{1/2}v$ we have $v^\top H[v]v = z^\top R(x,v)z$, so
\[
|H[v,v,v]| \le \norm{R(x,v)}_\op\,\norm{z}^2 \le \norm{R(x,v)}_F\,\norm{z}^2
= \sqrt{\tr R(x,v)^2}\; v^\top A(x) v,
\]
and the right-hand side is $(D^2F(x)[v,v])^{1/2}\, D^2p(x)[v,v]$.
\end{proof}

In the terminology of \cite{nesterov1994interior}, Lemma~\ref{lem:compat} says the objective $p$ is compatible
with the barrier $F$. The bound with $\norm{R}_\op$ is stronger; we do not need it here, but it
may give better constants.

\begin{theorem}\label{thm:sc}
For every $t \ge 0$, $\Phi_t$ is self-concordant on $\Sint$.
\end{theorem}

\begin{proof}
Fix $x \in \Sint$ and $v \in \R^n$, and set
\[
a = t\, v^\top A(x)v \ge 0, \qquad r = \tr R(x,v)^2 \ge 0.
\]
Then
\[
D^2\Phi_t(x)[v,v] = a + r, \qquad D^3\Phi_t(x)[v,v,v] = t\,H[v,v,v] - 2\tr R(x,v)^3.
\]
By the definition of self-concordance, we therefore want to show that
\[
\big|\, t\,H[v,v,v] - 2\tr R(x,v)^3 \,\big| \le 2(a + r)^{3/2}.
\]
By Lemma~\ref{lem:compat}, $|t\,H[v,v,v]| \le a\sqrt{r}$. If $\lambda_1,\dots,\lambda_n$ are the
eigenvalues of the symmetric matrix $R = R(x,v)$, then
\[
|\tr R^3| \le \sum_i |\lambda_i|^3 \le \Big(\sum_i \lambda_i^2\Big)^{3/2} = r^{3/2}.
\]
Hence
\[
\big|D^3\Phi_t(x)[v,v,v]\big| \le a\sqrt{r} + 2r^{3/2} = \sqrt{r}\,(a + 2r),
\]
and it remains to show that
\[
\sqrt{r}\,(a + 2r) \le 2(a + r)^{3/2}.
\]
The case $r = 0$ is immediate. For $r > 0$, square both sides, divide by $r^3$ and set
$s = a/r \ge 0$. The claim becomes $(s + 2)^2 \le 4(s + 1)^3$, which holds because
\[
4(s+1)^3 - (s+2)^2 = 4s^3 + 11s^2 + 8s \ge 0. \qedhere
\]
\end{proof}

Closedness of $\Phi_t$ holds because $F \to +\infty$ at the boundary of $S$ while $p$ is bounded
on bounded sets.

\begin{remark}\label{rem:mono}
In the proof, $D^2\Phi_t(x)[v,v] = a + r$ splits into the barrier term $r = D^2F(x)[v,v]$ and the
term $a = t\,v^\top A(x)v$, which is nonnegative because $p$ is convex on $S$. In matrix form,
$\nabla^2\Phi_t(x) = t\,A(x) + \nabla^2 F(x)$, so for all $t \ge s \ge 0$ and $x \in \Sint$,
\[
\nabla^2\Phi_t(x) - \nabla^2\Phi_s(x) = (t - s)\,A(x) \succeq 0,
\qquad
\nabla^2\Phi_s(x) - \nabla^2 F(x) = s\,A(x) \succeq 0,
\]
that is,
\[
\nabla^2 \Phi_t(x) \succeq \nabla^2 \Phi_s(x) \succeq \nabla^2 F(x).
\]
For a linear objective all three Hessians coincide. Here they do not, and the path-following
analysis uses the ordering in two places. In Proposition~\ref{prop:gap} it bounds the barrier
term in the local norm of $\Phi_t$, through
$h^\top\nabla^2F(x)\,h \le h^\top\nabla^2\Phi_t(x)\,h$. In Lemma~\ref{lem:tupdate}, a larger
matrix gives a smaller dual norm, so norms measured with $\nabla^2\Phi_{t^+}(x)$ are bounded by
those measured with $\nabla^2\Phi_t(x)$ or with $\nabla^2 F(x)$.
\end{remark}

\section{The central path}\label{sec:path}

For $t > 0$, the central path is
\[
x_t = \operatorname*{argmin}_{x \in \Sint} \Phi_t(x).
\]
In this section, we show that it exists and is unique (Proposition~\ref{prop:exist}), that it
approximates $p^*$ to within $n/t$ (Proposition~\ref{prop:gap}), and that it converges to the
local minimum of $p$ when it exists (Proposition~\ref{prop:limit}).

Throughout, we extend $\Phi_t$ by $+\infty$ outside $\Sint$. The existence of the central path
rests on one property of $\Phi_t$ along rays, together with a fact about convex sets: a nonempty
closed convex set is unbounded if and only if it contains a ray $\{x + \alpha d : \alpha \ge 0\}$,
$d \ne 0$, from each of its points \cite[Thms.~8.3 and 8.4]{rockafellar1970convex}.

\begin{lemma}[Growth along rays]\label{lem:ray}
For every $t > 0$ and every $d \ne 0$, $\Phi_t(\alpha d) \to +\infty$ as $\alpha \to \infty$.
\end{lemma}

\begin{proof}
Since $\Sint$ is convex and contains $0$, the set $\{\alpha \ge 0 : \alpha d \in \Sint\}$ is an
interval containing $0$. If it is bounded, then $\Phi_t(\alpha d) = +\infty$ for all large
$\alpha$. Otherwise the whole ray lies in $\Sint$, and the restriction of $p$ to it is the univariate cubic
\[
p(\alpha d) = \tfrac{\alpha^3}{6}\, H[d,d,d] + \tfrac{\alpha^2}{2}\, d^\top Q d + \alpha\, b^\top d.
\]
Since the ray lies in $S$, this univariate cubic is convex on all of $[0,\infty)$. A univariate
cubic $c_3\alpha^3/6 + c_2\alpha^2/2 + c_1\alpha$ is convex on $[0,\infty)$ exactly when
$c_2 \ge 0$ and $c_3 \ge 0$, since its second derivative $c_3\alpha + c_2$ is a line. Hence
$H[d,d,d] \ge 0$.

If $H[d,d,d] > 0$, the leading term of $p(\alpha d)$ is cubic with positive coefficient. If
$H[d,d,d] = 0$, then $p(\alpha d)$ is a quadratic with leading coefficient $\tfrac12 d^\top Q d > 0$,
since $Q \succ 0$. In either case $p(\alpha d)$ grows at least like $\alpha^2$.

Meanwhile, since every eigenvalue $\mu_i$ of $\alpha H[d] + Q$ is positive and can be bounded from above by $\alpha\norm{H[d]}_\op + \norm{Q}_\op$, we have
\[
F(\alpha d) = -\log\det\big(\alpha H[d] + Q\big) = -\log \prod_{i=1}^n \mu_i
\ge -n\log\big(\alpha\norm{H[d]}_\op + \norm{Q}_\op\big),
\]
which decreases only logarithmically in $\alpha$. Hence $\Phi_t(\alpha d) = t\,p(\alpha d) + F(\alpha d) \to +\infty$.
\end{proof}

With Lemma~\ref{lem:ray} in place, existence is a straightforward application of the standard
fact that a closed proper convex function with no direction of recession attains its minimum
\cite[Thm.~27.1(d)]{rockafellar1970convex}.

\begin{proposition}[Existence]\label{prop:exist}
For every $t > 0$, $\Phi_t$ has a unique minimizer $x_t \in \Sint$.
\end{proposition}

\begin{proof}
The sublevel set $L = \{x \in \Sint : \Phi_t(x) \le \Phi_t(0)\}$ is convex, since $\Phi_t$ is convex
on $\Sint$, and it contains $0$. It is closed in $\R^n$: $\Phi_t$ is continuous on $\Sint$, and
$F(x) \to +\infty$ as $x$ approaches the boundary of $S$ while $p$ stays bounded on bounded sets, so
no sequence in $L$ converges to a point of $\partial S$. If $L$ were unbounded, it would contain a
ray $\{\alpha d : \alpha \ge 0\}$ with $d \ne 0$, on which $\Phi_t \le \Phi_t(0)$; this contradicts
Lemma~\ref{lem:ray}. So $L$ is compact, and $\Phi_t$ attains its minimum on $L$, which is its
minimum over $\Sint$. The minimizer is unique because $\Phi_t$ is strictly convex on $\Sint$, since
$\nabla^2\Phi_t \succeq tA \succ 0$ there.
\end{proof}

Next we show that the central path approaches the optimal value of~\eqref{eq:P}.

\begin{proposition}[Gap bound]\label{prop:gap}
$p^*$ is finite, and for every $t > 0$
\[
p(x_t) - p^* \le \frac{n}{t}.
\]
More generally, write $\lambda_t(x) \coloneqq \lambda_{\Phi_t}(x)$. If $x \in \Sint$ satisfies
$\lambda_t(x) \le \eta < 1$, then
\[
p(x) - p^* \le \frac{1}{t}\left( n + \frac{(\sqrt{n} + \eta)\,\eta}{1-\eta} \right).
\]
\end{proposition}

This is the standard bound for linear objectives \cite[Thm.~4.2.7]{nesterov2013introductory}, and
the proof follows the standard one with two changes. First, where the standard proof uses linearity
of the objective $c^\top x$, for instance in the identity
\[
c^\top(x_t - y) = \tfrac1t\,\nabla F(x_t)^\top(y - x_t),
\]
we use convexity of $p$ on $S$, which turns each such identity into an inequality. Second, the
standard proof measures distances in the local norm of $\nabla^2 F(x)$, which for a linear objective
is the Hessian of $\Phi_t$. Here we use the local norm of $\nabla^2\Phi_t(x)$, and compare the two by
Remark~\ref{rem:mono}.

\begin{proof}
Let $y \in S$ be arbitrary. The optimality condition for $x_t$ is
\[
t\,\nabla p(x_t) = -\nabla F(x_t).
\]
By convexity of $p$ on $S$ and \ref{fact:nu},
\[
p(x_t) - p(y) \le \nabla p(x_t)^\top (x_t - y) = \tfrac{1}{t}\,\nabla F(x_t)^\top (y - x_t)
\le \tfrac{n}{t}.
\]
Since $y \in S$ is arbitrary, $p^* \ge p(x_t) - n/t > -\infty$ and $p(x_t) - p^* \le n/t$.

For the approximate case, let $h = x - x_t$ and
$\norm{h}_x \coloneqq \big(h^\top\nabla^2\Phi_t(x)\,h\big)^{1/2}$. By \ref{fact:dist}, applied to
$\Phi_t$, whose minimizer is $x_t$,
\[
\norm{h}_x \le \frac{\lambda_t(x)}{1 - \lambda_t(x)} \le \frac{\eta}{1 - \eta}.
\]
By convexity of $p$ on $S$ and $t\nabla p(x) = \nabla\Phi_t(x) - \nabla F(x)$,
\[
t\,\big(p(x) - p(x_t)\big) \le t\,\nabla p(x)^\top h
= \nabla\Phi_t(x)^\top h - \nabla F(x)^\top h.
\]
The first term is at most $\lambda_t(x)\,\norm{h}_x$, by the Cauchy--Schwarz inequality in the
norm of $\nabla^2\Phi_t(x)$. For the second, the barrier inequality of \ref{fact:barrier} and
Remark~\ref{rem:mono} give
\[
|\nabla F(x)^\top h| \le \sqrt{n}\,\big(h^\top\nabla^2F(x)\,h\big)^{1/2} \le \sqrt{n}\,\norm{h}_x.
\]
Together,
\[
t\,\big(p(x) - p(x_t)\big) \le \big(\lambda_t(x) + \sqrt{n}\big)\norm{h}_x
\le \frac{(\eta + \sqrt{n})\,\eta}{1-\eta}.
\]
Adding the exact bound finishes the proof.
\end{proof}

Finally, we show that the central path converges to the minimizer of~\eqref{eq:P} when $p$ has a
local minimum.

\begin{proposition}[Limit of the path]\label{prop:limit}
Every limit point of $x_t$ as $t \to \infty$ minimizes $p$ over $S$. If $p$ has a local minimum
$\bar x$, then $\bar x$ is the unique minimizer of $p$ over $S$, $x_t \to \bar x$, and
$\norm{x_t - \bar x} = O(1/t)$.
\end{proposition}

\begin{proof}
\emph{Limit points.} Each $x_t$ lies in $S$, and $p(x_t) \le p^* + n/t$ by
Proposition~\ref{prop:gap}. Since $S$ is closed and $p$ is continuous, every limit point $x$ of
$x_t$ lies in $S$ and satisfies $p(x) \le p^*$, so it minimizes $p$ over $S$.

\emph{Uniqueness.} Let $\bar x$ be a local minimum of $p$. Since $Q \succ 0$, $\bar x$ is the unique
local minimum, is strict, and satisfies $A(\bar x) \succ 0$
\cite{ahmadi2022complexity,ramana1995some}, so $\bar x \in \Sint$. Since the minimizers
of~\eqref{eq:P} are the closure of the set of local minima \cite[Thm.~4.7]{ahmadi2022complexity},
$\bar x$ is the unique minimizer of $p$ over $S$.

\emph{Convergence.} For $t \ge 1$ the path lies in the level set $\{x \in S : p(x) \le p^* + n\}$,
which is bounded because the level set $\{x \in S : p(x) \le p^*\} = \{\bar x\}$ is
\cite[Cor.~8.7.1]{rockafellar1970convex}. A bounded path whose only limit point is $\bar x$
converges to $\bar x$.

\emph{Rate.} We first bound the gradient of $p$ along the path:
\[
\norm{\nabla p(x_t)} = \frac{\norm{\nabla F(x_t)}}{t} \le \frac{C}{t},
\]
for some constant $C$ and all large $t$.
This follows from the optimality condition $t\,\nabla p(x_t) = -\nabla F(x_t)$, since
$x_t \to \bar x \in \Sint$ and $\nabla F$ is continuous on $\Sint$, so $\nabla F(x_t)$ is bounded
for large $t$.

We then lower bound the gradient near $\bar x$. With $\mu > 0$ the smallest eigenvalue of
$A(\bar x)$ and $\norm{H} = \max_{\norm{u}=1}\norm{H[u]}_\op$, the exact expansion
$\nabla p(\bar x + h) = A(\bar x)\,h + \tfrac12 H[h]\,h$ gives
\[
\norm{\nabla p(\bar x + h)} \ge \mu\norm{h} - \tfrac12\norm{H}\norm{h}^2 \ge \tfrac{\mu}{2}\norm{h}
\qquad \text{whenever } \norm{h}\,\norm{H} \le \mu.
\]

Combining the two with $h = x_t - \bar x$, for all large $t$,
\[
\norm{x_t - \bar x} \le \frac{2C}{\mu\, t}. \qedhere
\]
\end{proof}

When $p$ has no local minimum, any minimizer of $p$ over $S$ lies on $\partial S$, where $A$ is
singular, and the rate argument above does not apply. The objective values still converge, since
Proposition~\ref{prop:gap} gives $p(x_t) - p^* \le n/t$ without any assumption on the minimizer.

\section{Path-following algorithm and complexity}\label{sec:alg}

The algorithm and its analysis are the standard short-step method for self-concordant barriers
\cite{renegar2001mathematical}. The usual analysis assumes a linear objective $c^\top x$, and uses
linearity in three places: $tc^\top x + F$ is self-concordant because $F$ is, $t$ can be increased
because all the Hessians $\nabla^2\Phi_t$ equal $\nabla^2 F$, and the final accuracy bound. These are
replaced by Theorem~\ref{thm:sc}, Lemma~\ref{lem:tupdate} and Proposition~\ref{prop:gap}; the rest of
the analysis carries over unchanged.

\begin{lemma}[Updating $t$]\label{lem:tupdate}
Let $x \in \Sint$ satisfy $\lambda_t(x) \le \eta$, and let $t^+ = (1 + \delta)t$. Then
\[
\lambda_{t^+}(x) \le (1+\delta)\,\eta + \delta\sqrt{n}.
\]
\end{lemma}

This is the standard recursion, with one change in the proof. For a linear objective,
\[
\nabla^2\Phi_{t^+} = \nabla^2\Phi_t = \nabla^2 F;
\]
here the Hessian grows with $t$, and we use the monotonicity of Remark~\ref{rem:mono} instead.

\begin{proof}
Since $t^+\nabla p = (1 + \delta)(\nabla\Phi_t - \nabla F)$,
\[
\nabla\Phi_{t^+}(x) = (1 + \delta)\nabla\Phi_t(x) - \delta\nabla F(x).
\]
Measure both terms in the dual norm of $\nabla^2\Phi_{t^+}(x)$, which by Remark~\ref{rem:mono}
dominates both $\nabla^2\Phi_t(x)$ and $\nabla^2F(x)$. The first term then has norm at most
$(1 + \delta)\lambda_t(x)$, and by \ref{fact:barrier} the second has norm at most
\[
\delta\,\norm{\nabla F(x)}_{\nabla^2F(x)^{-1}} \le \delta\sqrt{n}. \qedhere
\]
\end{proof}

The algorithm itself is standard.

\begin{algorithm}[Short-step path following]\label{alg:short}
Input: $t_0 > 0$, $\varepsilon > 0$, and a point $x^0 \in \Sint$ with
$\lambda_{t_0}(x^0) \le 1/9$. Set $t = t_0$, $x = x^0$ and $\delta = 1/(8\sqrt{n})$.
\begin{enumerate}[label=\arabic*.]
  \item Repeat while $t < 1.25n/\varepsilon$: set $t \leftarrow (1 + \delta)t$, then do step 2.
  \item Take one full Newton step on $\Phi_t$:
        \[
        x \leftarrow x - \nabla^2\Phi_t(x)^{-1}\nabla\Phi_t(x).
        \]
  \item Return $x$.
\end{enumerate}
\end{algorithm}

\begin{theorem}\label{thm:complexity}
Algorithm~\ref{alg:short} keeps $\lambda_t(x) \le 1/9$ and every iterate in $\Sint$. It stops after
at most
\[
\left\lceil (1 + 8\sqrt{n})\,\log\frac{1.25\,n}{t_0\varepsilon} \right\rceil
\]
Newton steps, at a point with $p(x) - p^* \le \varepsilon$.
\end{theorem}

The proof is the standard one, with Theorem~\ref{thm:sc}, Lemma~\ref{lem:tupdate} and
Proposition~\ref{prop:gap} in place of their linear-objective counterparts.

\begin{proof}
Apply Lemma~\ref{lem:tupdate} with $\eta = 1/9$ and $\delta = 1/(8\sqrt{n})$:
\[
\lambda_{t^+}(x) \le \frac{1 + \delta}{9} + \delta\sqrt{n} \le \frac{1 + 1/8}{9} + \frac18 = \frac14.
\]
By \ref{fact:newton}, which applies since $\Phi_{t^+}$ is self-concordant (Theorem~\ref{thm:sc}),
the Newton step stays in $\Sint$ and gives
\[
\lambda_{t^+}(x^+) \le \left(\frac{1/4}{3/4}\right)^2 = \frac19.
\]
Since $\log(1 + \delta) \ge \delta/(1 + \delta)$, reaching $t_{\mathrm{final}} = 1.25n/\varepsilon$
takes at most $\lceil (1 + 1/\delta)\log(t_{\mathrm{final}}/t_0) \rceil$ updates. At termination,
Proposition~\ref{prop:gap} with $\eta = 1/9$ gives, for $n \ge 1$,
\[
p(x) - p^* \le \frac{1}{t}\left(n + \frac{\sqrt{n} + 1}{8}\right) \le \frac{1.25\,n}{t}
\le \varepsilon. \qedhere
\]
\end{proof}

Theorem~\ref{thm:complexity} assumes a starting point near the central path. How our
implementation obtains one, and the step-size rule it uses in practice, are described in
Section~\ref{sec:practical}.

\section{Implementation and per-iteration cost}\label{sec:impl}

One Newton step on $\Phi_t$ costs $O(n^4)$ operations and $O(n^3)$ memory, the same memory as
storing $H$.

\paragraph{Derivatives.} With the Cholesky factorization $A(x) = LL^\top$, define
$B_i = L^{-1}H_iL^{-\top}$. Then
\[
\nabla F(x)_i = -\tr B_i, \qquad \nabla^2 F(x)_{ij} = \langle B_i, B_j \rangle_F,
\]
\[
\nabla \Phi_t(x) = t\big(\tfrac12 H[x]x + Qx + b\big) + \nabla F(x), \qquad
\nabla^2\Phi_t(x) = t\,A(x) + \nabla^2 F(x).
\]

\begin{table}[!htbp]
\centering
\begin{tabular}{@{}clc@{}}
\toprule
Step & Operation & Cost \\
\midrule
1 & Form $A(x) = Q + \sum_i x_i H_i$ and $\nabla p(x)$ & $O(n^3)$ \\
2 & Cholesky of $A(x)$; failure certifies $x \notin \Sint$ & $O(n^3)$ \\
3 & Form all $B_i$ (two triangular solves each) & $O(n^4)$ \\
4 & Gram matrix $\langle B_i, B_j\rangle$ as one $n^2 \times n$ matrix product & $O(n^4)$ \\
5 & Solve the $n\times n$ Newton system & $O(n^3)$ \\
\bottomrule
\end{tabular}
\caption{Cost of one Newton step on $\Phi_t$.}
\label{tab:cost}
\end{table}

Steps 3 and 4 dominate and are level-3 BLAS operations. In step 4, stack $\operatorname{vec}(B_i)$
as the columns of an $n^2\times n$ matrix $M$ and compute $M^\top M$.

\paragraph{Comparison with the SDP lifting.} The formulations~\eqref{eq:sdpg}
and~\eqref{eq:sdpr} have about $n^2/2$ scalar variables and two $(n + 1)\times(n + 1)$
semidefinite blocks. A generic
primal-dual interior point solver forms and factors an $m\times m$ Schur complement with
$m \approx n^2/2$, which costs $O(n^6)$ per iteration. Both approaches need
$O(\sqrt{n}\log(1/\varepsilon))$ iterations in theory, so the direct barrier method saves roughly
a factor of $n^2$ per iteration. Structure-exploiting SDP solvers may narrow this gap; we have not
compared against them.

Sparse or low-rank slices $H_i$ reduce the cost of steps 3 and 4 directly.

\section{Numerical experiments}\label{sec:exp}

We compare the interior point method (IPM) of Sections~\ref{sec:sc}--\ref{sec:impl} with the SDP
approach of \cite{zhang2022third}, which solves \SDPG{} and falls back on \SDPR{} as described in
Section~\ref{sec:prelim}, and with
ordinary Newton's method on $\nabla p = 0$ started from $x = 0$. Ordinary Newton is included because $p$ is
convex on $S$, so one may ask whether the barrier is needed at all. We report results separately for
\emph{interior} instances, where $p$ has a local minimum, and \emph{boundary} instances,
where the minimizer of $p$ over $S$ lies on $\partial S$.

When $p$ has a local minimum, the IPM and the SDP approach return the same point, since that
point is the unique minimizer of~\eqref{eq:P} (Proposition~\ref{prop:limit}) and the SDP approach
recovers it \cite[Thm.~4.7 and Cor.~6.5]{ahmadi2022complexity}. When the minimizer lies on $\partial S$, it
is not clear in advance that they agree: the IPM returns a minimizer of~\eqref{eq:P}, while the SDP
approach returns a solution of \SDPR{}, which is not known to be exact for~\eqref{eq:P}. We
therefore also compare \SDPR{} with the IPM directly on boundary instances. Empirically, they return
the same point.

Our findings, over $2264$ instances, are as follows.
\begin{itemize}
  \item \emph{Reliability.} The IPM found the minimizer of~\eqref{eq:P} on every instance, in both
        regimes.
  \item \emph{Cost relative to the SDP.} The IPM is faster than the SDP approach on every family. On
        random cubics the median speedup grows with $n$, from about $12$ (interior) and $6$
        (boundary) at $n = 5$ to about $38$ and $27$ at $n = 50$.
  \item \emph{Cost relative to ordinary Newton.} When $p$ has a local minimum, ordinary Newton usually finds
        it in fewer iterations and less time than the IPM, though it converged to a different
        stationary point on $172$ of $1429$ such instances, nearly all of them Taylor models of the Beale
        and Himmelblau functions.
  \item \emph{Boundary instances.} When the minimizer lies on $\partial S$, $p$ has no stationary
        point in $\Sint$, and ordinary Newton never succeeded; the IPM, or an SDP, is required.
  \item \emph{\SDPR{} and the IPM.} On every boundary instance where the reference implementation
        used the \SDPR{} solution ($832$ of $835$), \SDPR{} and the IPM returned the same point, to
        within solver tolerance.
\end{itemize}
We consider two settings: random cubic polynomials (Section~\ref{sec:exp-random}), and cubic
subproblems arising in third-order Newton methods, namely Taylor models of standard test functions
on a grid of expansion points (Section~\ref{sec:exp-newton}). In both settings each instance is a
single subproblem; we do not run the outer third-order method.

\subsection{Implementation details}\label{sec:practical}

The following choices are made for practical implementation. They do not affect the analysis of
Sections~\ref{sec:sc}--\ref{sec:alg}, which concerns the short-step method from a starting point
near the central path.
\begin{itemize}
    \item \emph{Starting point.} Algorithm~\ref{alg:short} starts near the central path. We start
        from the given interior point $x = 0$ and minimize $\Phi_{t_0}$ by damped Newton steps,
        \[
        x \leftarrow x - \frac{1}{1 + \lambda_{t_0}(x)}\,\nabla^2\Phi_{t_0}(x)^{-1}\nabla\Phi_{t_0}(x),
        \]
        until $\lambda_{t_0}(x) \le 1/9$. This is the standard procedure; each step decreases
        $\Phi_{t_0}$ by at least a fixed amount, so it terminates after finitely many steps
        \cite{renegar2001mathematical}.
  \item \emph{Step-size rule.} Instead of the short-step update of Algorithm~\ref{alg:short}, our
        implementation increases $t$ by a factor of $10$ and recenters with damped Newton steps
        until $\lambda_t(x) \le 1/9$, a common practical choice. The analysis of
        Section~\ref{sec:alg} is for the short-step rule.
  \item \emph{Feasibility test.} A trial point lies in $\Sint$ exactly when the Cholesky
        factorization of $A$ succeeds, so backtracking on Cholesky failure keeps damped steps
        feasible.
  \item \emph{Initial $t$ and stopping rule.} We take
        \[
        t_0 = \frac{1}{b^\top Q^{-1} b},
        \]
        which makes the Newton decrement of $t_0 p$ at $x = 0$ equal to one, and stop when
        $1.25n/t \le \varepsilon\max(1,|p(x)|)$. A fixed $t_0 = 1$ with an absolute tolerance
        can fail on badly scaled models.
  \item \emph{Polishing.} Near a local minimum $\bar x$ (Proposition~\ref{prop:limit}),
        $A(x)$ is well conditioned. One can then switch to plain Newton on $\nabla p(x) = 0$, whose
        Jacobian is $A(x)$, for quadratic convergence.
  \item \emph{Boundary minimizers.} When the minimizer of $p$ over $S$ lies on $\partial S$,
        $A(x_t)$ becomes ill conditioned as $t$ grows. The certified bound $n/t$ lets one stop at
        moderate $t$.
\end{itemize}

\paragraph{Setup.} All experiments were run on a Windows 11 workstation with an AMD Zen~5
processor (32 hardware threads) and 128\,GB of RAM, using Python 3.13, NumPy 2.3 with Intel MKL,
CVXPY 1.8 and MOSEK 11.1. SDP subproblems are solved through CVXPY with MOSEK. The IPM uses $t$ increased by a factor of $10$, centering
tolerance $1/9$, $\varepsilon = 10^{-8}$ and polishing. A returned point $x$ is compared with a
reference point $x_{\mathrm{ref}}$, the better of the IPM and SDP solutions among those feasible to
machine precision, through the relative gap and the relative distance
\[
\frac{p(x) - p(x_{\mathrm{ref}})}{1 + |p(x_{\mathrm{ref}})|}, \qquad
\frac{\norm{x - x_{\mathrm{ref}}}}{1 + \norm{x_{\mathrm{ref}}}},
\]
and counts as optimal if its Hessian violation is at most $10^{-7}$ and its relative gap at most
$10^{-6}$. An instance is classified as interior if the IPM certifies a stationary point with
$\nabla^2 p \succ 0$, and as boundary otherwise.

\subsection{Random cubics}\label{sec:exp-random}

We draw $Q = GG^\top/n + 0.1 I$ with $G$ Gaussian, $b$ Gaussian, and $H$ a symmetrized Gaussian
tensor scaled by $\sigma/\sqrt{n}$, with $n \in \{5, 10, 20, 30, 50\}$,
$\sigma \in \{0.005, 0.03, 0.5\}$ and $20$ instances for each pair. Small $\sigma$ tends to give
interior instances and large $\sigma$ boundary ones; of the $300$ instances, $108$ are interior and
$192$ boundary. Table~\ref{tab:random} reports the results.

\begin{table}[!htbp]
\centering
\begin{tabular}{@{}rrrrrrrrrr@{}}
\toprule
 & & \multicolumn{3}{c}{Success (\%)} & \multicolumn{2}{c}{Median Iterations} & \multicolumn{3}{c}{Median Time (ms)} \\
\cmidrule(lr){3-5}\cmidrule(lr){6-7}\cmidrule(lr){8-10}
$n$ & $N$ & IPM & SDP & Newton & IPM & Newton & IPM & SDP & Newton \\
\midrule
\multicolumn{10}{@{}l}{\emph{Interior instances}} \\
5 & 34 & 100 & 100 & 94 & 6 & 4 & 1.72 & 20.1 & 0.14 \\
10 & 21 & 100 & 100 & 100 & 6 & 4 & 2.06 & 38.2 & 0.17 \\
20 & 19 & 100 & 100 & 100 & 7 & 4 & 2.88 & 95.4 & 0.21 \\
30 & 16 & 100 & 100 & 100 & 9 & 4 & 5.00 & 194 & 0.25 \\
50 & 18 & 100 & 100 & 100 & 11 & 5 & 16.3 & 612 & 0.50 \\
\midrule
\multicolumn{10}{@{}l}{\emph{Boundary instances}} \\
5 & 26 & 100 & 100 & 0 & 42 & -- & 5.62 & 36.0 & -- \\
10 & 39 & 100 & 100 & 0 & 42 & -- & 6.25 & 67.3 & -- \\
20 & 41 & 100 & 100 & 0 & 46 & -- & 9.44 & 171 & -- \\
30 & 44 & 100 & 100 & 0 & 46 & -- & 15.3 & 332 & -- \\
50 & 42 & 100 & 100 & 0 & 48 & -- & 44.4 & 1210 & -- \\
\bottomrule
\end{tabular}
\caption{Comparison of success rate, iteration count, and runtime on random cubic instances. $N$ is the number of instances; success means producing the solution to~(\ref{eq:P}). On boundary instances ordinary Newton has no stationary
point in $\Sint$ to converge to, so its iteration count and time are not reported. IPM iterations are Newton steps on the barrier; ordinary Newton iterations are steps on $\nabla p = 0$.}
\label{tab:random}
\end{table}

On interior instances all three methods succeed, apart from two instances at $n = 5$ where ordinary
Newton converged to a different stationary point. Ordinary Newton needs a median of $4$ or $5$
iterations, against $6$ to $11$ for the IPM, and is $12$ to $32$ times faster. The IPM in turn is
$12$ to $39$ times faster than the SDP approach. On boundary instances the picture
changes: ordinary Newton never succeeds, either stopping at the iteration limit of $100$ ($112$
instances) or converging to a stationary point outside $S$ ($80$ instances), while the IPM and the
SDP approach succeed on every instance. The IPM needs a median of $42$ to $48$ Newton steps here, as the
central path must be followed to the boundary, and remains $6$ to $27$ times faster than the SDP.

To test robustness, we also ran two structured variants with $20$ instances each: $Q$ with
eigenvalues log-spaced in $[1/\kappa, 1]$ and random eigenvectors, for
$\kappa \in \{10^2, 10^4, 10^6\}$ and $\sigma = 0.03$; and low-rank tensors
$H = \sum_k w_k\, u_k \otimes u_k \otimes u_k$ of rank $1$ or $2$ with unit vectors $u_k$ and
Gaussian weights scaled by $0.3$. Table~\ref{tab:variants} summarizes the results.

\begin{table}[!htbp]
\centering
\begin{tabular}{@{}lrrrrrrr@{}}
\toprule
 & & \multicolumn{3}{c}{Success (\%)} & \multicolumn{1}{c}{Iter.} & \multicolumn{2}{c}{Time (ms)} \\
\cmidrule(lr){3-5}\cmidrule(lr){6-6}\cmidrule(lr){7-8}
Variant & Int.\,/\,Bdry & IPM & SDP & Newton & IPM & IPM & SDP \\
\midrule
\multicolumn{8}{@{}l}{\emph{Ill-conditioned $Q$}} \\
$n = 10$, $\kappa = 10^{2}$ & 0 / 20 & 100 & 95 & 0 & 47 & 7.28 & 67.7 \\
$n = 10$, $\kappa = 10^{4}$ & 0 / 20 & 100 & 100 & 0 & 50 & 7.46 & 74.3 \\
$n = 10$, $\kappa = 10^{6}$ & 0 / 20 & 100 & 100 & 0 & 50 & 7.63 & 81.4 \\
$n = 20$, $\kappa = 10^{2}$ & 0 / 20 & 100 & 90 & 0 & 47 & 9.76 & 182 \\
$n = 20$, $\kappa = 10^{4}$ & 0 / 20 & 100 & 100 & 0 & 48 & 13.4 & 232 \\
$n = 20$, $\kappa = 10^{6}$ & 0 / 20 & 100 & 100 & 0 & 45 & 12.7 & 229 \\
\multicolumn{8}{@{}l}{\emph{Low-rank $H$}} \\
$n = 10$, rank 1 & 17 / 3 & 100 & 100 & 85 & 11 & 2.64 & 37.8 \\
$n = 10$, rank 2 & 5 / 15 & 100 & 100 & 25 & 42 & 6.06 & 66.6 \\
$n = 20$, rank 1 & 13 / 7 & 100 & 100 & 65 & 12 & 3.69 & 98.7 \\
$n = 20$, rank 2 & 13 / 7 & 100 & 100 & 65 & 14 & 3.71 & 97.3 \\
\bottomrule
\end{tabular}
\caption{Structured random cubics, pooled over both regimes. Int.\,/\,Bdry gives the number of
interior and boundary instances; iterations and times are medians.}
\label{tab:variants}
\end{table}

The ill-conditioned instances are all boundary instances: with small eigenvalues in $Q$, the cubic
term dominates. The IPM succeeds on all of them, with about $47$ Newton steps independently of
$\kappa$, and ordinary Newton on none. The reference SDP implementation failed on three instances with
$\kappa = 10^2$. On these, it rejected the \SDPR{} solution returned by the solver as infeasible,
under its feasibility tolerance of $10^{-8}$, and returned the \SDPG{} solution instead, with relative objective
gap between $0.51$ and $0.80$. Solving \SDPR{} on the same instances
with a different solver (Clarabel) gives a feasible point within relative distance
$2\cdot 10^{-5}$ of the IPM solution, so the failure lies in the implementation's acceptance test
rather than in \SDPR{} itself. On the low-rank instances, all methods except ordinary Newton succeed in
both regimes.

\subsection{Subproblems from third-order Newton methods}\label{sec:exp-newton}

The second setting consists of cubic models as they arise inside a third-order Newton method. For
each of the Beale, Himmelblau, Bohachevsky and McCormick functions, the test functions of
\cite{zhang2022third} (see also \cite{adorio2005mvf}), we form the cubic Taylor model at every point of a $21 \times 21$ grid over the search box used there (see Table~\ref{tab:testfun}). We regularize as recommended at the end of \cite[Sec.~4.2]{zhang2022third}, using the minimum eigenvalue of the Hessian plus a small constant as the Levenberg--Marquardt parameter: if the Hessian at the expansion point has smallest eigenvalue below $10^{-2}$, we shift it so that this eigenvalue becomes $10^{-2}$.

\begin{table}[!htbp]
\centering
\small
\renewcommand{\arraystretch}{1.3}
\begin{tabular}{@{}llll@{}}
\toprule
Function & $f(x,y)$ & Local minima in the search region & Search region \\
\midrule
Beale &
  \begin{tabular}[t]{@{}l@{}}
    $(1.5 - x + xy)^2$ \\
    $\quad {}+ (2.25 - x + xy^2)^2$ \\
    $\quad {}+ (2.625 - x + xy^3)^2$
  \end{tabular} &
  $(3,\, 0.5)$ &
  $[2, 3.5] \times [0, 1]$ \\
Himmelblau &
  \begin{tabular}[t]{@{}l@{}}
    $(x^2 + y - 11)^2$ \\
    $\quad {}+ (x + y^2 - 7)^2$
  \end{tabular} &
  \begin{tabular}[t]{@{}l@{}}
    $(3,\, 2)$ \\ $(-2.8051,\, 3.1313)$ \\ $(-3.7793,\, -3.2832)$ \\ $(3.5844,\, -1.8481)$
  \end{tabular} &
  $[-5, 5]^2$ \\
Bohachevsky &
  \begin{tabular}[t]{@{}l@{}}
    $x^2 + 2y^2 - 0.3\cos(3\pi x)$ \\
    $\quad {}- 0.4\cos(4\pi y) + 0.7$
  \end{tabular} &
  \begin{tabular}[t]{@{}l@{}} $(0,\, 0)$ \\ and $14$ others \end{tabular} &
  $[-1, 1]^2$ \\
McCormick &
  \begin{tabular}[t]{@{}l@{}}
    $\sin(x + y) + (x - y)^2$ \\
    $\quad {}- 1.5x + 2.5y + 1$
  \end{tabular} &
  \begin{tabular}[t]{@{}l@{}} $(-0.5472,\, -1.5472)$ \\ $(2.5944,\, 1.5944)$ \end{tabular} &
  $[-1.5, 4] \times [-3, 4]$ \\
\bottomrule
\end{tabular}
\caption{Test functions of Section~\ref{sec:exp-newton}, from \cite{zhang2022third,adorio2005mvf}.
Local minima are those inside the search region, rounded to four decimals. The McCormick function is
unbounded below on $\mathbb{R}^2$.}
\label{tab:testfun}
\end{table}

Each grid point defines a single subproblem: the model is solved once by each method, and no
iterations of the outer method are taken. The purpose of this setting is to sample, across the
whole domain, the interior and boundary models that a third-order Newton method encounters, and to
compare the subproblem solvers on them. It is not a measurement of the third-order Newton method
itself. A comparison of complete runs with IPM and SDP subproblems, in iterations and total time,
would be more informative about end-to-end performance; since the two return the same step up to
solver tolerance (Table~\ref{tab:sdpr}), we expect the iterates to coincide and the difference to
lie in the cost per step.

\begin{figure}[!htbp]
\centering
\includegraphics[width=\textwidth]{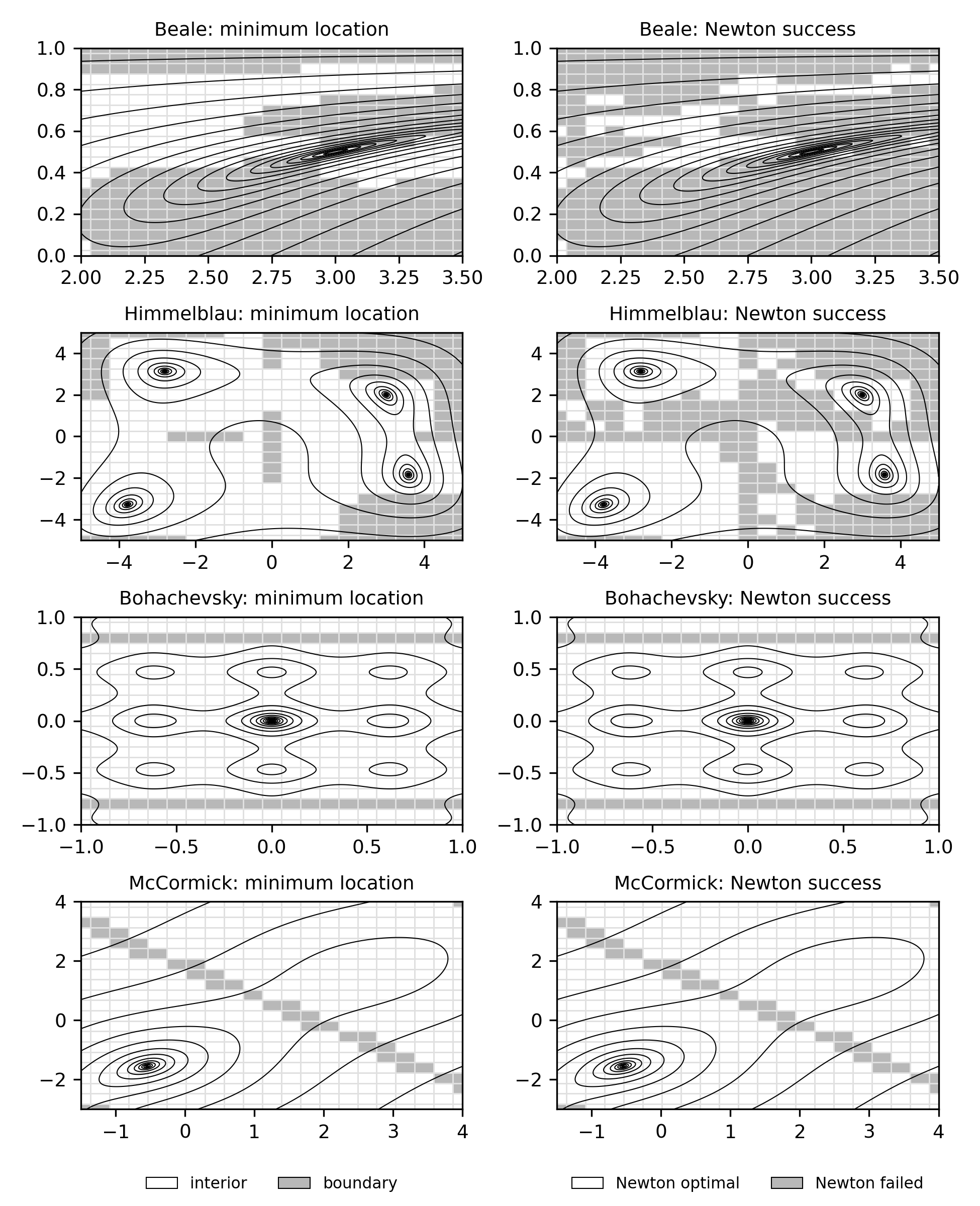}
\caption{Expansion points of the $21 \times 21$ grid over contours of $\log(f - \min f + 10^{-3})$.
Left: boundary models are gray, interior models white. Right: models on which ordinary Newton failed
are gray, those on which it returned the minimizer white.}
\label{fig:taylor-maps}
\end{figure}

Of the $1764$ models, $1273$ are interior and $491$ boundary. The split varies strongly with
the function (Table~\ref{tab:taylor}): $282$ of the $441$ Beale models are boundary models, but only
$35$ of the McCormick models. Figure~\ref{fig:taylor-maps} shows that expansion points near a local minimum of $f$ usually give interior models, which is to be expected since Taylor expansions close to a local minimum themselves have local minima. For Beale, however, the grid is too coarse for the sharpness of its
valley, but nonetheless the third-order method does converge from those initial points~\cite{zhang2022third}.

\begin{table}[!htbp]
\centering
\begin{tabular}{@{}lrrrrrrrrr@{}}
\toprule
 & & \multicolumn{3}{c}{Success (\%)} & \multicolumn{2}{c}{Iterations} & \multicolumn{3}{c}{Time (ms)} \\
\cmidrule(lr){3-5}\cmidrule(lr){6-7}\cmidrule(lr){8-10}
Function & $N$ & IPM & SDP & Newton & IPM & Newton & IPM & SDP & Newton \\
\midrule
\multicolumn{10}{@{}l}{\emph{Interior models}} \\
Beale & 159 & 100 & 100 & 43 & 12 & 9 & 2.14 & 10.8 & 0.26 \\
Himmelblau & 309 & 100 & 100 & 74 & 28 & 15 & 3.35 & 10.9 & 0.40 \\
Bohachevsky & 399 & 100 & 100 & 100 & 28 & 15 & 2.76 & 10.8 & 0.31 \\
McCormick & 406 & 100 & 100 & 100 & 15 & 7 & 2.03 & 10.6 & 0.21 \\
\midrule
\multicolumn{10}{@{}l}{\emph{Boundary models}} \\
Beale & 282 & 100 & 100 & 0 & 42 & -- & 5.34 & 20.2 & -- \\
Himmelblau & 132 & 100 & 100 & 0 & 36 & -- & 4.91 & 20.1 & -- \\
Bohachevsky & 42 & 100 & 100 & 0 & 52 & -- & 5.37 & 19.5 & -- \\
McCormick & 35 & 100 & 100 & 0 & 42 & -- & 4.74 & 19.2 & -- \\
\bottomrule
\end{tabular}
\caption{Cubic Taylor models of the test functions on a $21 \times 21$ grid ($n = 2$). Columns as
in Table~\ref{tab:random}.}
\label{tab:taylor}
\end{table}

The IPM and the SDP approach found the minimizer on every model. Ordinary Newton succeeded on every
interior McCormick and Bohachevsky model, but on only $43$\% of interior Beale models and $74$\%
of interior Himmelblau models, converging to a different stationary point on the rest
($91$ and $79$ models). On boundary models it never succeeded: on $451$ of the $491$ it stopped at
the iteration limit of $100$, and on the other $40$ it converged to a stationary point outside $S$.
Comparing the two rows of Figure~\ref{fig:taylor-maps}, its failures cover the boundary regions
and extend into the interior ones.

\begin{figure}[!htbp]
\centering
\includegraphics[width=\textwidth]{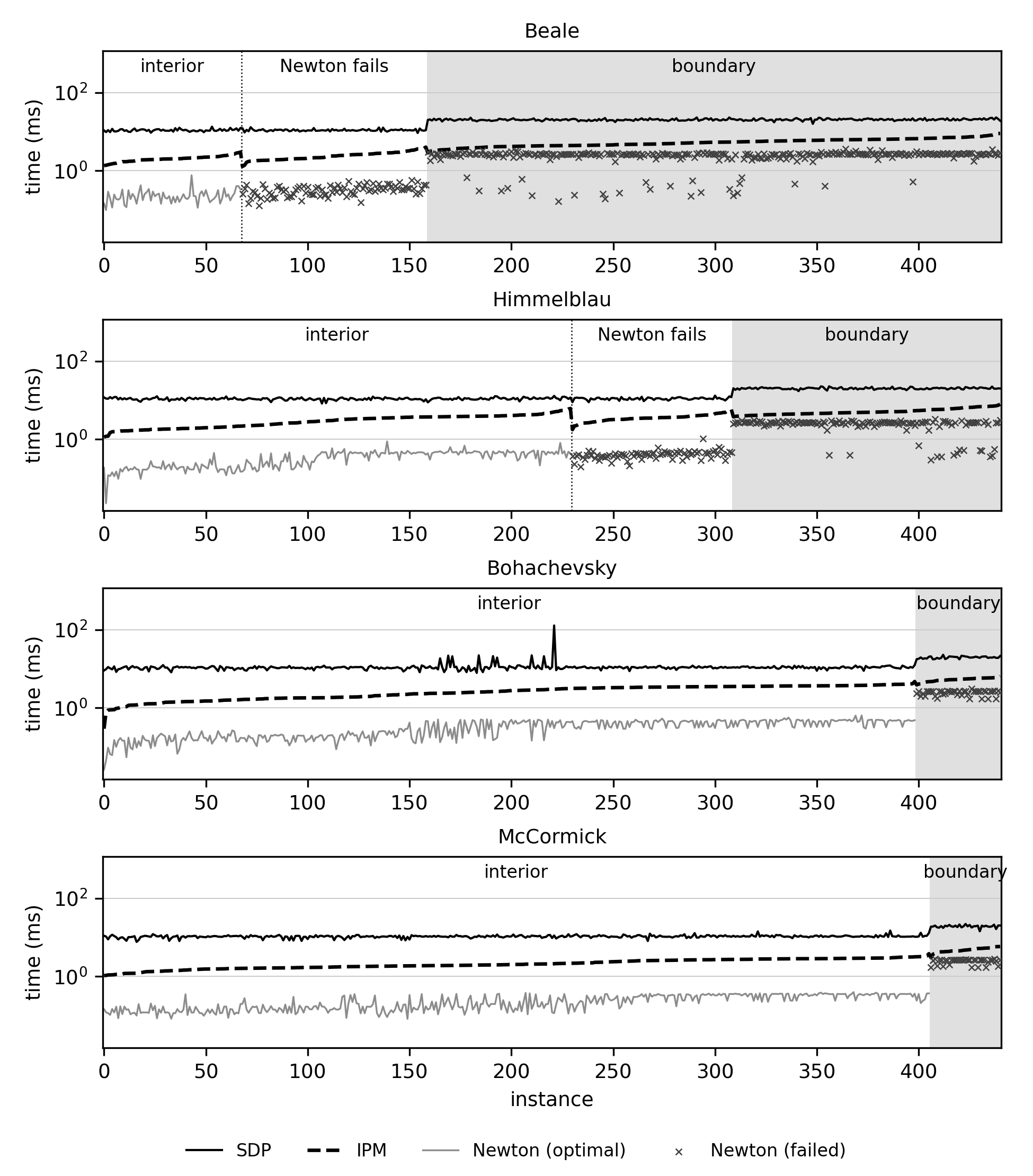}
\caption{Time per subproblem for the $441$ models of each function. Models are grouped into
interior models on which ordinary Newton succeeds, interior models on which it fails, and boundary
models (shaded), and sorted by IPM time within each group. Failed ordinary Newton runs are marked $\times$. On boundary models most stop at the iteration limit of $100$, so their time reflects the limit rather than the problem; the remaining failures, on both kinds of model, converge to a stationary point outside $S$.}
\label{fig:taylor-runtimes}
\end{figure}

Figure~\ref{fig:taylor-runtimes} shows the time per model. With $n = 2$ the SDP is small, and the
IPM's advantage is correspondingly smaller than on random cubics: its median time is $3$ to $5$
times lower than the SDP's on both kinds of model. Ordinary Newton, when it succeeds, is about $9$ to $10$
times faster than the IPM. The IPM needs a median of $12$ to $28$ Newton steps on interior models
and $36$ to $52$ on boundary models.

\paragraph{\SDPR{} and the IPM on boundary instances.} Table~\ref{tab:sdpr} compares the \SDPR{}
solution with the IPM solution on every boundary instance, up to solver tolerance. Aside from the significant speed difference, we recommend using the IPM for reliability; on three ill-conditioned instances the SDP approach returned a point with relative objective gap between $0.51$ and $0.80$ (Section~\ref{sec:exp-random}), while the IPM's iterates are strictly feasible by construction.

\begin{table}[!htbp]
\centering
\begin{tabular}{@{}lrrrrr@{}}
\toprule
 & & \multicolumn{2}{c}{Relative distance} & \multicolumn{2}{c}{Relative gap} \\
\cmidrule(lr){3-4}\cmidrule(lr){5-6}
Setting & $N$ & median & max & min & max \\
\midrule
Random cubics & 192 & $4.0\cdot 10^{-6}$ & $5.8\cdot 10^{-5}$ & $-5.3\cdot 10^{-8}$ & $9.3\cdot 10^{-8}$ \\
Ill-conditioned $Q$ & 117\textsuperscript{a} & $2.5\cdot 10^{-6}$ & $5.9\cdot 10^{-5}$ & $-2.4\cdot 10^{-6}$ & $-2.4\cdot 10^{-9}$ \\
Low-rank $H$ & 32 & $7.7\cdot 10^{-6}$ & $7.9\cdot 10^{-5}$ & $-1.7\cdot 10^{-9}$ & $2.0\cdot 10^{-8}$ \\
Taylor models (grid) & 491 & $4.3\cdot 10^{-6}$ & $6.8\cdot 10^{-5}$ & $-5.5\cdot 10^{-8}$ & $1.5\cdot 10^{-8}$ \\
\bottomrule
\end{tabular}
\caption{\SDPR{} versus the IPM on boundary instances: relative distance
$\norm{x_{\mathrm{R}} - x_{\mathrm{IPM}}}/(1 + \norm{x_{\mathrm{IPM}}})$ and relative gap
$(p(x_{\mathrm{R}}) - p(x_{\mathrm{IPM}}))/(1 + |p(x_{\mathrm{IPM}})|)$; a negative gap means
\SDPR{} is lower. \textsuperscript{a}Excludes the three instances on which the reference
implementation rejected the \SDPR{} solution (see text).}
\label{tab:sdpr}
\end{table}

\section{Conclusion and open questions}\label{sec:conc}

Minimizing a cubic over its convexity region is a well-behaved interior point problem; the
log-determinant barrier of the Hessian is compatible with the cubic itself, and the standard
short-step analysis carries over with the same $O(\sqrt{n}\log(n/\varepsilon))$ bound from a point near the central path. The method works in $n$ variables at $O(n^4)$ per step, addressing a major computational concern for
third-order Newton methods raised in \cite{zhang2022third}. We close with two questions left open in our experiments.

{\bf Ordinary Newton and the IPM.} When $p$ has a local minimum, ordinary Newton's method
on $\nabla p = 0$ usually finds it in fewer iterations than the IPM and in an order of magnitude
less time (Section~\ref{sec:exp}). It is not reliable, however; it can converge to a saddle point
or local maximum of $p$, and when the minimizer of~\eqref{eq:P} lies on $\partial S$ it cannot
succeed at all, since $p$ then has no stationary point in $\Sint$. Is there a method between the
two, with the cost of ordinary Newton on interior instances and the guarantees of the IPM on all of
them?
 
Until then, we recommend running ordinary Newton first and falling back on the IPM. If ordinary Newton's method returns a second-order point, then that solution is used; otherwise the IPM is run from
$x = 0$. Since ordinary Newton converged within $27$ iterations on every instance where it
succeeded in our experiments, a small iteration cap bounds the cost of a failed attempt.

{\bf Exactness of \SDPR{}.} On every boundary instance that used \SDPR{} solution, the IPM returned the same point, that is, the minimizer of~\eqref{eq:P}, to within solver tolerance (Table~\ref{tab:sdpr}). It may be of value to determine whether \SDPR{} is an exact relaxation of~\eqref{eq:P} whenever $Q \succ 0$, though given that the work herein is intended to replace \SDPR{}, this would mainly be of theoretical interest.

\section{Statements and Declarations}

\paragraph{Funding.} The author did not receive support from any organization for the submitted work.
\paragraph{Competing interests.} The author has no relevant financial or non-financial interests to disclose.
\paragraph{Code and data availability.} The code implementing the methods and the scripts and data
for the experiments of Section~\ref{sec:exp} are available at \url{https://github.com/jeffreyzhang92/Cubic_IPM}.
\paragraph{Use of AI tools.} Generative AI was used in preparing this work. AI was used for writing, mathematical brainstorming, and implementing methods and visualizations. The author designed the study, ran all experiments, checked every proof and numerical claim, revised the text, and takes full responsibility for the content of the article.

\bibliographystyle{plain}
\bibliography{references}

@article{ahmadi2022complexity,
  title={Complexity aspects of local minima and related notions},
  author={Ahmadi, Amir Ali and Zhang, Jeffrey},
  journal={Advances in Mathematics},
  volume={397},
  pages={108119},
  year={2022},
  publisher={Elsevier}
}

@article{cai2026globally,
  title={A Globally Convergent Third-Order {N}ewton Method via Unified Semidefinite Programming Subproblems},
  author={Cai, Yubo and Zhu, Wenqi and Cartis, Coralia and Zardini, Gioele},
  journal={arXiv preprint arXiv:2603.09682},
  year={2026}
}

@book{nesterov2013introductory,
  title={Introductory lectures on convex optimization: A basic course},
  author={Nesterov, Yurii},
  year={2013},
  publisher={Springer Science \& Business Media}
}

@book{nesterov1994interior,
  title={Interior-point polynomial algorithms in convex programming},
  author={Nesterov, Yurii and Nemirovskii, Arkadii},
  year={1994},
  publisher={SIAM}
}

@book{rockafellar1970convex,
  title={Convex analysis},
  author={Rockafellar, Ralph Tyrell},
  year={1970},
  publisher={Princeton University Press}
}

@article{zhang2022third,
  title={Third-Order {N}ewton Methods with Semidefinite Programming},
  author={Zhang, Jeffrey},
  journal={arXiv preprint arXiv:2209.10051},
  year={2022}
}

@article{alizadeh1995interior,
  title={Interior point methods in semidefinite programming with applications to combinatorial optimization},
  author={Alizadeh, Farid},
  journal={SIAM journal on Optimization},
  volume={5},
  number={1},
  pages={13--51},
  year={1995},
  publisher={SIAM}
}

@article{helmberg1996interior,
  title={An interior-point method for semidefinite programming},
  author={Helmberg, Christoph and Rendl, Franz and Vanderbei, Robert J and Wolkowicz, Henry},
  journal={SIAM Journal on optimization},
  volume={6},
  number={2},
  pages={342--361},
  year={1996},
  publisher={SIAM}
}

@article{vandenberghe1996semidefinite,
  title={Semidefinite programming},
  author={Vandenberghe, Lieven and Boyd, Stephen},
  journal={SIAM review},
  volume={38},
  number={1},
  pages={49--95},
  year={1996},
  publisher={SIAM}
}

@article{todd2001semidefinite,
  title={Semidefinite optimization},
  author={Todd, Michael J},
  journal={Acta Numerica},
  volume={10},
  pages={515--560},
  year={2001},
  publisher={Cambridge University Press}
}

@article{jarre1992interior,
  title={Interior-point methods for convex programming},
  author={Jarre, Florian},
  journal={Applied Mathematics and Optimization},
  volume={26},
  number={3},
  pages={287--311},
  year={1992},
  publisher={Springer}
}

@article{den1992classical,
  title={On the classical logarithmic barrier function method for a class of smooth convex programming problems},
  author={Den Hertog, Dick and Roos, Cornelis and Terlaky, Tam{\'a}s},
  journal={Journal of Optimization Theory and Applications},
  volume={73},
  number={1},
  pages={1--25},
  year={1992},
  publisher={Springer}
}

@book{renegar2001mathematical,
  title={A mathematical view of interior-point methods in convex optimization},
  author={Renegar, James},
  year={2001},
  publisher={SIAM}
}

@book{vandenberghe2004convex,
  title={Convex optimization},
  author={Boyd, Stephen and Vandenberghe, Lieven},
  year={2004},
  publisher={Cambridge university press}
}

@misc{adorio2005mvf,
  title={{MVF} -- Multivariate Test Functions Library in {C} for Unconstrained Global Optimization},
  author={Adorio, Ernesto P. and Diliman, U. P.},
  howpublished={University of the Philippines Diliman},
  year={2005}
}

@article{ramana1995some,
  title={Some geometric results in semidefinite programming},
  author={Ramana, Motakuri V. and Goldman, Alan J.},
  journal={Journal of Global Optimization},
  volume={7},
  number={1},
  pages={33--50},
  year={1995}
}

\end{document}